\documentclass[5p]{elsarticle}

\usepackage[T1]{fontenc}
\usepackage{lmodern}
\usepackage{amsmath,amssymb,amsfonts}
\usepackage{amsthm}
\usepackage{booktabs}
\usepackage{array}
\usepackage{enumitem}
\usepackage{needspace}
\AddToHookNext{shipout/before}{%
    \global\advance\hoffset by 4mm
    }
\AddToHookNext{shipout/after}{%
    \global\advance\hoffset by -4mm
}
\usepackage{multirow}
\usepackage{xurl}
\usepackage[hidelinks]{hyperref}
\usepackage{mathtools}
\usepackage{multirow}
\usepackage[linesnumbered,ruled,vlined]{algorithm2e}
\usepackage{graphicx,algpseudocode}
\usepackage{color}
\usepackage{footnote}
\usepackage{color}
\usepackage{makecell}

\journal{Automatica}
\biboptions{sort&compress}

\def\defas{\ensuremath{\mathrel{:=}}}

\def\Set#1#2{\ensuremath{
\left\{#1\,\middle|\,#2\right\}
}}

\def\dist{\mathrm{dist}}

\def\dh{\mathbf{d}_{\mathrm{H}}^{\mathrm{s}}}

\def\Comp{\mathcal{K}(\mathbb{R}^{n})}

\def\CompDOA{\mathcal{K}_{{\mathcal{D}}_{\mathcal{A}}}(\mathbb{R}^{n})}

\def\sbvf{\omega_o}

\def\norm#1{\|  #1 \| }

\DeclareMathDelimiter{\orbrack}{\mathopen}{operators}{"5D}{largesymbols}{"03}
\DeclareMathDelimiter{\clbrack}{\mathclose}{operators}{"5B}{largesymbols}{"02}

\newtheorem{theorem}{Theorem}
\newtheorem{lemma}[theorem]{Lemma}

\newtheorem{assumption}{Assumption}

\usepackage{xcolor}

\newproof{pf}{Proof}

\begin{document}

\begin{frontmatter}


\title{Certified Stabilization of Nonlinear Discrete-Time Systems with Input and State Constraints via Set-Based Value Functions and Physics-Informed Neural Networks\texorpdfstring{\\[5pt]{\normalsize\itshape Preprint under review by the coauthors.}}{}}

\author[inst1]{Stryder Hamilton\corref{cor1}}
\ead{sihamilt@uwaterloo.ca}

\author[inst1,inst3]{Mohamed Serry}
\author[inst2]{S. Sivaranjani}
\author[inst1]{Jun Liu}

\cortext[cor1]{Corresponding author.}

\affiliation[inst1]{
  organization={Department of Applied Mathematics, University of Waterloo},
  addressline={200 University Ave. West},
  city={Waterloo},
  postcode={N2L 3L3},
  country={Ontario, Canada}
}
\affiliation[inst2]{
organization={School of Industrial Engineering, Purdue University},
addressline={15 N Grant Street},
city={West Lafayette},
postcode={47907},
country={Indiana, USA}
}

\affiliation[inst3]{
  organization={Department of  Mechanical and Mechatronics Engineering, University of Waterloo},
  addressline={200 University Ave. West},
  city={Waterloo},
  postcode={N2L 3L3},
  country={Ontario, Canada}
}
\begin{abstract}
Stabilizing nonlinear discrete-time systems over their entire domain of stabilization (DOS), or a substantial portion thereof, remains challenging, particularly under input constraints and when formal guarantees are required. In this paper we present a learning and verification framework based on recently developed set-based value functions that characterize the DOS. Their Bellman/Zubov-type difference equations guide the physics-informed training of neural value-function approximations. These approximations are then used to train neural controllers that approximate the corresponding minimizing control policies. To certify safe stabilization, we learn a Lyapunov function for the resulting closed-loop dynamics and apply formal verification tools to establish its validity over a certified region of attraction (ROA) strictly within our chosen state constraints. We demonstrate the framework through four numerical examples, each highlighting a distinct strength or essential aspect of the approach: three two-dimensional systems—the forced Van der Pol oscillator, a path-tracking system, and a sheared oscillator with an analytically characterized DOS—and a three-dimensional torque-rate pendulum. For each example, we certify an ROA for a controller that switches between neural feedback and a local linear-quadratic regulator. To emphasize the extended capacity of our framework, we identify a subset of the verified Van der Pol ROA where every admissible input increases the learned singleton evaluation of the DOS characterization. Code, additional plots, and numerical tests are available at \url{https://github.com/Stryder984/pinn-discrete-time-set-based-input-constrained.git}.

\end{abstract}


\end{frontmatter}

\section{Introduction}
Consider an inverted pendulum with bounded torque \cite{furuta1978computer}. When a given feedback law cannot recover the pendulum after a large disturbance, it is important to distinguish the limitations of that controller from those imposed by the dynamics and the input bounds. The domain of stabilization (DOS) makes this distinction: it consists of the initial states from which \emph{some} admissible control sequence can drive the system to its target.

We consider the discrete-time system
\begin{equation}\label{eq:System}
x_{k+1}=f(x_k,u_k),\qquad x_k\in\mathbb R^n,\quad u_k\in U,
\end{equation}
where $f$ is continuous, $U\subset\mathbb R^m$ is compact, and the target $\mathcal A$ is a compact controlled invariant set \cite{blanchini1999set,blanchini2008set}. For a fixed feedback law, convergence to $\mathcal A$ defines its domain of attraction (DOA), which can be substantially smaller than the DOS. Our objective is to construct a controller whose certified region of attraction (ROA) captures a substantial portion of the DOS.

A challenge with input-constrained stabilization is that the guarantees of an unconstrained controller may be lost upon saturation \cite{Windup_1989,Sontag_sussman_linear,FULLER_linear_saturating}. Established synthesis methods include linearization \cite{weiss1972controllabilityrealization}, sliding mode control \cite{koshkouei2000slidingmode}, feedback linearization \cite{arandabricaire1996linearizationdiscrete,jakubczyk1987feedbacklinearization}, and model predictive control \cite{grne2016nonlinearmodel}. We exploit the tractability of a local linear-quadratic regulator (LQR), but seek a larger certified ROA through nonlinear feedback.

Lyapunov functions provide a natural means to certify such a region \cite{lyapunov1992generalproblem,bof2018lyapunov}. In particular, for a continuous closed-loop map $g$ with a locally exponentially stable origin and positive-definite quadratic cost $\alpha$, the accumulated cost $V_g(x)=\sum_{k\ge0}\alpha(g^k(x))$ characterizes the DOA \cite{serry2025safedomains}. The bounded transformation $1-\exp(-V_g)$ obeys a discrete-time Zubov equation. This characterization, however, presupposes a controller.

Control Lyapunov functions (CLFs) instead require the existence of a decreasing admissible input at each state outside the target. They can be constructed through linear matrix inequalities \cite{computationalLyap2015,doi:10.1137/1.9781611970777}, sum-of-squares methods \cite{kundu2015sumsquares,papachristodoulou2005tutorialsum,papachristodoulou2002constructionlyapunov}, and local approximations \cite{topcu2008localstability}; smooth CLFs exist for globally asymptotically stabilizable discrete-time systems \cite{kellett2004discretetime}. Of particular interest are maximal CLFs, whose domains characterize the DOS \cite{grne2000computingcontrol,camilli2001generalizationzubov,camilli2005calculating}. The optimal accumulated cost for an appropriate stage cost $\alpha$ satisfies the Bellman equation \cite{bellman1957dynamic,grne2007approximatelyoptimal,grune2020bellman}
\begin{equation}\label{eq:Bellman}
V(x)=\alpha(x)+\inf_{u\in U}V(f(x,u)).
\end{equation}
Its minimizing feedback supplies a decrease guarantee where $V$ is finite, but computing such a value over a large domain is difficult, particularly as the state dimension grows \cite{grne2021overcomingcurse}.

An alternative is the recently developed set-based characterization \cite{serry2026setbasedvaluefunctioncharacterization}, which reverses the order of summation and minimization: at each horizon, one minimizes the stage cost over the corresponding reachable set, then sums these minima. The resulting singleton value $v$ is finite precisely on the DOS under the assumptions in Section~\ref{sec:ValueFunctions}. The bounded set-based value $\mathcal W$, with $\mathcal W(\{x\})=1-\exp(-v(x))$, satisfies a Zubov-type equation on sets. In contrast to \eqref{eq:Bellman}, the residual evaluated at a singleton compares its value to that of the entire one-step reachable set, so an input minimization is not required in every residual evaluation. This provides a means to learn the DOS before specifying a feedback law.

A consequence of this reformulation is that the minimizing states at different horizons need not lie on the same trajectory. Consequently, minimizing $v(f(x,u))$ need not decrease $v$ at every step. Section~\ref{sec:ValueFunctions} addresses when this greedy feedback nevertheless stabilizes the target, using a correction based on the defect of the singleton Bellman equation. We then use the learned DOS to guide synthesis, rather than require its approximation to serve directly as a Lyapunov certificate.

Neural networks (NNs) provide flexible approximations \cite{cybenko1989approximation,lu2017expressive} for ROA estimation \cite{richards2018lyapunov}, controller and certificate synthesis \cite{chang2019neural,dai2021lyapunovstable,yang2024lyapunov}, and value-function learning \cite{liu2025physicsinformed,liu2025formally,serry2025safedomains}. Physics-informed neural networks (PINNs) incorporate the residuals of governing equations into training \cite{lagaris1998artificialneural,raissi2019physicsinformed}, including Lyapunov and Zubov equations \cite{meng2024physicsinformed,liu2025physicsinformed,serry2026saferobust,serry2025safedomains}. A small sampled residual is not a stability guarantee. Neural-network verifiers such as $\alpha$-$\beta$-CROWN can bound outputs over continuous regions \cite{shi2024genbab,zhang22babattack,zhang2018efficient,xu2020automatic,xu2021fast,wang2021beta,zhang2022general,zhou2024scalable}. While verification can inform iterative training \cite{dai2020counterexample,dai2021lyapunovstable,yang2024lyapunov,li2025twostage}, in our framework it is a separate stage applied to the trained networks, without counterexample-driven refinement.

\paragraph{Contributions}
Building on \cite{serry2026setbasedvaluefunctioncharacterization}, we make the following contributions.
\begin{enumerate}[leftmargin=*,itemsep=2pt,topsep=2pt]
\item We establish that exact singleton-value minimization preserves the DOS and target, and derive a sufficient condition on the Bellman defect for asymptotic stabilization throughout the DOS (Theorems~\ref{thm:greedy} and~\ref{thm:main}).
\item We develop a physics-informed training procedure in which the controller-independent DOS approximation guides both state sampling and control labeling. A separate value function is learned for the closed-loop dynamics, allowing certification even when the original candidate does not decrease.
\item We establish verifiable conditions for a switching controller that combines the learned feedback with a local stabilizer (Theorem~\ref{thm:asymptotic-convergence}). These certify an invariant ROA and containment within the learning domain. Four numerical examples illustrate the construction, including a comparison with an exact DOS.
\end{enumerate}
The framework thus separates discovering where stabilization is possible from certifying that a particular controller achieves it.

\section{Notation and preliminaries}
\label{sec:Preliminaries}
We use $\mathbb Z_+=\{0,1,2,\ldots\}$, $\mathbb N=\{1,2,\ldots\}$, and $\mathbb R_+=[0,\infty)$. For sets $X$ and $Y$, $Y^X$ denotes the set of maps from $X$ to $Y$.

Let $\mathcal K(X)$ denote the nonempty compact subsets of $X\subseteq\mathbb R^n$. For a vector norm $\norm{\cdot}$, the point-to-set distance is $\dist(x,S):=\inf_{y\in S}\norm{x-y}$. We write $\dh$ for the symmetric Hausdorff distance induced by this norm on $\mathcal K(X)$.

For a scalar function $h$ on $\mathbb R^n$, we write $\Omega(h,c):=\{x\in\mathbb R^n:h(x)\le c\}$ for its inclusive sublevel set.

\section{Problem formulation}
\label{sec:ProblemFormulation}
\subsection{Trajectories and reachable sets}
A control sequence $\pi\colon\mathbb{Z}_{+}\to U$ and an initial condition $x\in\mathbb{R}^{n}$ determine a trajectory $\varphi_{x}^{\pi}\colon\mathbb{Z}_{+}\to\mathbb{R}^{n}$ satisfying
\[
\varphi_{x}^{\pi}(0)=x,~
\varphi_{x}^{\pi}(k+1)
=f\bigl(\varphi_{x}^{\pi}(k),\pi(k)\bigr),
\quad k\in\mathbb{Z}_{+}.
\]
A state-feedback controller $\tilde{u}\colon\mathbb{R}^{n}\to U$ induces the closed-loop system
\begin{equation}\label{eq:f sys autonomous}
x_{k+1}=g_{\tilde{u}}(x_k)
:=f\bigl(x_k,\tilde{u}(x_k)\bigr),
\quad k\in\mathbb{Z}_{+}.
\end{equation}
Starting from $x$, the induced sequence $\tilde\pi(k)=\tilde u(g_{\tilde u}^k(x))$ gives $\varphi_x^{\tilde\pi}(k)=g_{\tilde u}^k(x)$.

  Using the function $f$, we define the map  $F\colon \mathcal{K}(\mathbb{R}^{n})\rightarrow \mathcal{K}(\mathbb{R}^{n})$ as follows:
$$
F(X)\defas f(X,U)=\bigcup_{(x,u)\in X\times U}\{f(x,u)\}.
$$
Note that
    $F$ is continuous w.r.t. Hausdorff distance $\dh$ \cite{serry2026saferobust}.
      
The  reachable set of $X\subseteq \mathbb{R}^{n}$ at time $k\in \mathbb{Z}_{+}$, under the dynamics of \eqref{eq:System}, is defined as:
    $$
\mathcal{R}(X,k)\defas\{y\in \mathbb{R}^{n}| \exists (x,\pi) \in X\times U^{\mathbb{Z}_{+}} ~\text{s.t.}~ y=\varphi_{x}^{\pi}(k)\}.
    $$   
For all $(X,k)\in \mathcal{K}(\mathbb{R}^{n})\times\mathbb{N}$, the reachable sets satisfy the semigroup property 
    $$
    \mathcal{R}(X,k)=F(\mathcal{R}(X,k-1))=\mathcal{R}(F(X),k-1)=F^{k}(X).
    $$
Here $F^k$ denotes the $k$-fold iterate of $F$. Additionally, for $X\in \Comp$, $\mathcal{R}(X,k)\in \Comp$  for all $k\in \mathbb{Z}_{+}$. Moreover, for fixed $k\in \mathbb{Z}_{+}$, $\mathcal{R}(\cdot,k)\colon \Comp\rightarrow \Comp$ is continuous w.r.t. the Hausdorff distance $\dh$ 
\cite{serry2026saferobust}.

\subsection{Invariant sets}
A set $Y\subseteq \mathbb{R}^{n}$ is \emph{forward invariant} under the autonomous system $x_{k+1}=g(x_k)$, where $g\colon \mathbb{R}^{n}\to \mathbb{R}^{n}$, if
$g(x)\in Y$ for every $x\in Y$.

Similarly, $Y$ is  a \emph{controlled-invariant set} (CIS), with respect to the control system $x_{k+1}=f(x_k,u_k)$,  if
$\forall x\in Y$, $\exists u\in U$ such that  $f(x,u)\in Y$.
These definitions are stated directly for discrete-time systems. Our analysis adopts the discrete-time control Lyapunov function perspective of Kellett and Teel~\cite{kellett2004discretetime} and uses the notion of controlled invariance employed in~\cite{serry2026saferobust,SerryLiu2024Underapproximating,yang2024lyapunov,grune2005setoriented}. With the notation introduced above, $Y$ is controlled invariant if and only if
\[
F(\{x\})\cap Y\neq\emptyset
\qquad \text{for every } x\in Y.
\]

\subsection{Domain of stabilization}
    Let  
$\mathcal{A} \in \mathcal{K}(\mathbb{R}^{n})$ be a controlled invariant set (CIS),  and  impose the following stabilizability assumption, which covers both exponential and polynomial stabilizability as special cases.

\begin{assumption}[Local $\ell_{p}$-stabilizability]\label{Assumption-stabilizable}
The set $\mathcal{A}$ is locally $\ell_p$-stabilizable. That is, there exist constants $r>0$, $M\ge 1$, $p>0$, and a function 
$\lambda:[0,r]\times \mathbb{Z}_{+}\to \mathbb{R}_{+}$ such that:
\begin{enumerate}
\item For each $k\in \mathbb{Z}_{+}$, $s\mapsto \lambda(s,k)$ is continuous, nondecreasing on $[0,r]$, and $\lambda(0,k)=0$. For each $s\in [0,r]$, $k\mapsto \lambda(s,k)$ is nonincreasing and $\lambda(s,0)\le s$;

\item $\sum_{k=0}^{\infty} \lambda(r,k)^p < \infty$;

\item For every $x\in \mathbb{R}^n$ with $\dist(x,\mathcal{A})\le r$, there exists $\pi\in U^{\mathbb{Z}_{+}}$ such that
\[
\dist\!\bigl(\varphi_x^\pi(k),\mathcal{A}\bigr)
\le M\,\lambda\!\bigl(\dist(x,\mathcal{A}),k\bigr),
\quad \forall k\in \mathbb{Z}_{+}.
\]
\end{enumerate}
\end{assumption}

The DOS w.r.t. $\mathcal{A}$,
$\mathcal{D}_{\mathcal{A}}\subseteq \mathbb{R}^{n}$, is defined as
$$
\mathcal{D}_{\mathcal{A}}\defas \left\{x\in \mathbb{R}^{n} \middle\vert \begin{array}{c}\exists \pi\in U^{\mathbb{Z}_{+}}~\text{s.t.}\\
      \lim_{k\rightarrow \infty} \dist( \varphi_{x}^{\pi}(k),\mathcal{A})=0\end{array}
\right\}.
$$

Note that $\mathcal{D}_{\mathcal{A}}$ is open.   

Our objective is to compute an accurate, certified control invariant underapproximation $\tilde{D}_{\mathcal{A}}\subseteq\mathcal{D}_{\mathcal{A}}$ that contains $\mathcal{A}$ in its interior, together with an admissible state-feedback controller $\tilde{u}$ under which every trajectory starting in $\tilde{D}_{\mathcal{A}}$ remains in this set and converges asymptotically to $\mathcal{A}$. That is,  $\tilde{D}_{\mathcal{A}}$ is a region of stabilization for the controlled system $x_{k+1}=f(x_{k},u_{k})$, or a region of attraction under the closed-loop dynamics $x_{k+1}=g_{\tilde{u}}(x_{k})$.


\section{Value Functions}
\label{sec:ValueFunctions}
We recall the set-based characterization of the DOS from \cite{serry2026setbasedvaluefunctioncharacterization} before examining how it can be used to construct a stabilizing controller.
\subsection{Definitions}
To this end, let $\alpha:\mathbb{R}^n \to \mathbb{R}_+$ be a continuous function satisfying
\begin{equation}\label{eq:AlphaBounds}
\underline{\alpha}\,\dist(x,\mathcal{A})^{\bar p}
\;\le\;
\alpha(x)
\;\le\;
\overline{\alpha}\,\dist(x,\mathcal{A})^{\bar p},
\quad x\in \mathbb{R}^n,
\end{equation}
for some constants $\underline{\alpha},\overline{\alpha}>0$ and $\bar p\ge p$. Such a function always exists; for instance, one may choose $\alpha(x)=\dist(x,\mathcal{A})^{p}$.

We define the value functions $\mathcal{V},\mathcal{W}:\Comp \to \mathbb{R}_+\cup\{\infty\}$, under the convention $\exp(-\infty)=0$, as follows:
\begin{align}
\mathcal{V}(X) &\defas \sum_{k=0}^{\infty} \Psi(\mathcal{R}(X,k)), \label{eq:Lyapunov1}\\
\mathcal{W}(X) &\defas 1 - \exp\big(-\mathcal{V}(X)\big), \label{eq:Lyapunov2}
\end{align}
where $\Psi:\Comp \to \mathbb{R}_+$ is given by
\begin{equation}\label{eq:Psi}
\Psi(X)\defas \inf_{y\in X} \alpha(y).
\end{equation}

\subsection{Properties}
The value functions $\mathcal{V}$ and $\mathcal{W}$ provide a characterization of the DOS, and have several important properties which we summarize below. To this end, define the following sets:
\begin{equation*}
\begin{aligned}
\mathbb{V}_{\infty} &\defas \{x\in \mathbb{R}^{n} \mid \mathcal{V}(\{x\})<\infty\}, \\
\mathbb{W}_{1} &\defas \{x\in \mathbb{R}^{n} \mid \mathcal{W}(\{x\})<1\},\\
\CompDOA& \defas \Set{X \in \Comp}{X \cap \mathcal{D}_{\mathcal{A}} \neq \emptyset},
\end{aligned}
\end{equation*}
and the functions
\begin{align}\label{eq:xi}
\xi(X)&\defas 1-\exp(-\Psi(X)),\\
\label{eq:beta}
\beta(X)&\defas \exp(\Psi(X))-1,~ X\in \Comp.
\end{align}
 The properties below follow from the characterization,
continuity, functional-equation, and uniqueness results in
\cite[Section~IV]{serry2026setbasedvaluefunctioncharacterization}.
\begin{theorem}
\label{lem:value-properties}
The following hold:
\begin{enumerate}
\item{Characterizing $\mathcal{D}_{\mathcal{A}}$}: $\mathbb{V}_{\infty}=\mathbb{W}_{1} = \mathcal{D}_{\mathcal{A}}$.
\item{Positive Definiteness}: $\mathcal{V}$ and $\mathcal{W}$ are positive definite in the sense that
$\mathcal{V}(X),\,\mathcal{W}(X) > 0$  for all $X \in \Comp$ with  $X \cap \mathcal{A} = \emptyset$,
and $\mathcal{V}(X) = \mathcal{W}(X) = 0$ whenever  $X \cap \mathcal{A} \neq \emptyset$.
\item{Monotonicity}:  $\mathcal{V}$ and $\mathcal{W}$ are monotone with respect to set inclusion, i.e., for $ X,Y \in \Comp$,
$X \subseteq Y \;\Rightarrow\; \mathcal{V}(X) \ge \mathcal{V}(Y), 
\quad \mathcal{W}(X) \ge \mathcal{W}(Y)$.
\item{Finiteness}: For every $X\in\Comp$,  $$X\in\CompDOA
~\Leftrightarrow~
\mathcal{V}(X)<\infty\Leftrightarrow \mathcal{W}(X)<1.
$$ 
\item{Continuity}: The function $\mathcal{V}$ is continuous on $\CompDOA$ and the function
   $\mathcal{W}$ is continuous over  $\Comp$.  
   \item{Lyapunov equation}: $\mathcal{V}$ satisfies
\begin{align}\label{eq:LyapunovEqn}
\mathcal V(X)=\Psi(X)+\mathcal V(F(X)),~X\in\Comp.
\end{align}
\item{Zubov equation}: For $X\in \Comp$,
 $\mathcal{W}$ satisfies
\begin{align}\label{eq:ZubovEqn1}
\mathcal W(X)-\mathcal W(F(X))&=\xi(X)(1-\mathcal W(F(X))),\\
\label{eq:ZubovEqn2}
\mathcal W(X)-\mathcal W(F(X))&=\beta(X)(1-\mathcal W(X)).
\end{align}

\item{Uniqueness of  $\mathcal{V}$}:  Let $\mathbf{v}\colon \Comp\rightarrow \mathbb{R}$   satisfy equation \eqref{eq:LyapunovEqn} over   
    $\Comp$  and be finite over $\CompDOA$. Moreover, for any   $X\in \CompDOA$
,  $\lim_{k\rightarrow \infty} \mathbf{v}(\mathcal{R}(X,k))=0
    $. Then,
    $
\mathbf{v}(X)=\mathcal{V}(X)$ for all such $X.
    $
    \item{Uniqueness of $\mathcal{W}$}:  Let $\mathbf{w}\colon \Comp\rightarrow \mathbb{R}$ be a bounded function  satisfying 
    equation \eqref{eq:ZubovEqn1} over $\Comp$ and for any  compact set $X\in \CompDOA$,    $\lim_{k\rightarrow \infty} \mathbf{w}(\mathcal{R}(X,k))=0
    $.  
Then, $\mathbf{w}=\mathcal{W}$.
\end{enumerate}
\end{theorem}

    

\subsection{One-step minimization and stability}
Consider the singleton restrictions
\[
v(x):=\mathcal{V}(\{x\}),\qquad w(x):=\mathcal{W}(\{x\}).
\]
On the DOS, $w=1-\exp(-v)$ is a strictly increasing transformation of $v$. The two functions therefore select the same minimizing inputs. The set-based recursion compares $\{x\}$ with the full reachable set $F(\{x\})$, whereas a CLF must decrease at some individual successor. In particular, the set-based equation does not itself establish decrease under the greedy controller. We first show that this controller preserves the DOS, then give a sufficient condition for convergence.
\begin{theorem}[Optimization-based control preserves DOS invariance]\label{thm:greedy}
Under the standing assumptions, for every $x\in\mathcal D_{\mathcal A}$, the minimum
\[
v_\star(x):=\min_{u\in U}v\bigl(f(x,u)\bigr)
\]
is finite and attained. Moreover, every minimizing input yields a successor in $\mathcal D_{\mathcal A}$.

Define an optimization-based feedback controller $\tilde u_\star\colon\mathcal D_{\mathcal A}\to U$ by selecting
\[
\tilde u_\star(x)\in
\operatorname*{arg\,min}_{u\in U}v\bigl(f(x,u)\bigr),
\qquad x\in\mathcal D_{\mathcal A},
\]
and let $g_\star(x):=f\bigl(x,\tilde u_\star(x)\bigr)$ denote the resulting closed-loop map. Every such selection renders both $\mathcal D_{\mathcal A}$ and $\mathcal A$ forward invariant:
\[
g_\star(\mathcal D_{\mathcal A})\subseteq\mathcal D_{\mathcal A},
\qquad
g_\star(\mathcal A)\subseteq\mathcal A.
\]
Furthermore, $v_\star$ and the Bellman defect $\delta$, defined as $$
\delta(x)
:=\alpha(x)+v_\star(x)-v(x)
=\alpha(x)+\min_{u\in U}v\bigl(f(x,u)\bigr)-v(x),
$$ 
$x\in\mathcal D_{\mathcal A}$, are continuous on $\mathcal D_{\mathcal A}$, with $\delta\geq0$ throughout $\mathcal D_{\mathcal A}$ and $v_\star=\delta=0$ on $\mathcal A$.
\end{theorem}
\noindent\emph{Proof.} See~\ref{app:greedy}.

Invariance alone does not establish convergence. The following condition bounds the defect along the minimizing feedback and yields an associated Lyapunov function.
\begin{theorem}[Optimization-based stabilization on the DOS]\label{thm:main}
Under the standing assumptions, fix an optimization-based controller $\tilde u_\star$ and corresponding closed-loop map $g_\star$ as defined in Theorem~\ref{thm:greedy}. Suppose there exist constants $\theta\geq0$ and $q\in[0,1)$ such that
\[
(1-\theta)\delta(x)+\theta\delta\bigl(g_\star(x)\bigr)
\leq q\alpha(x),
\qquad x\in\mathcal D_{\mathcal A}\setminus\mathcal A.
\]
Then the function
\[
L_\theta(x):=v(x)+\theta\delta(x),
\qquad x\in\mathcal D_{\mathcal A},
\]
is continuous and positive definite with respect to $\mathcal A$, and satisfies
\[
L_\theta\bigl(g_\star(x)\bigr)-L_\theta(x)
\leq-(1-q)\alpha(x),
\qquad x\in\mathcal D_{\mathcal A}.
\]
For every finite $c\geq0$, the sublevel set
\[
\bigl\{x\in\mathcal D_{\mathcal A}:L_\theta(x)\leq c\bigr\}
\]
is compact and forward invariant under $g_\star$.

Consequently, $\mathcal A$ is asymptotically stable under $\tilde{u}_{\star}$, and every trajectory starting in $\mathcal D_{\mathcal A}$ converges to $\mathcal A$. For any extension of $\tilde u_\star$ to a $U$-valued feedback on the full state space, the basin of attraction of $\mathcal A$ is exactly $\mathcal D_{\mathcal A}$.
\end{theorem}
\noindent\emph{Proof.} See ~\ref{app:dos-lyapunov}.

The reachable-set minima defining $v(x)$ may come from different trajectories at different horizons. The Bellman defect $\delta(x)=v_\star(x)-(v(x)-\alpha(x))$ measures the increase in the remaining cost when we commit to a single minimizing first input. If the bound in Theorem~\ref{thm:main} holds with $\theta=0$, then $\delta(x)\leq q\alpha(x)<\alpha(x)$ off $\mathcal A$, so $v$ itself decreases under the greedy feedback. For $\theta>0$, the bound couples the defects at $x$ and $g_\star(x)$. The corrected function $v+\theta\delta$ then decreases even on steps where $v$ increases.

\section{Preliminaries for the computational setup}
\label{NN background}
The preceding results motivate the use of the singleton value for control synthesis. To develop a computational procedure, we restrict the target to a singleton, taken to be $\mathcal A=\{0\}$ after translation.

\paragraph{State constraints}
\label{par:state-constraints}
Let $\mathbb X_f\subset\mathbb R^n$ be a compact learning domain containing the origin. We also use it as a state constraint: trajectories should remain in $\mathbb X_f$ while converging to the origin. The DOS characterization in Section~\ref{sec:ValueFunctions} imposes no state constraint and does not characterize the DOS within $\mathbb X_f$. Instead, we use the constraint to screen one-step successors when labeling controls in Section~\ref{sec:training-controller}. This screening does not guarantee that the learned feedback keeps trajectories in the domain. The containment guarantee comes from the formal checks in Section~\ref{sec:formal}, for the certified initial set under the switching controller.

\subsection{Computational assumptions and set representation}
\label{sec:computational-setting}

\begin{assumption}[Embedding]\label{assumption:embedding}
There is an injective map $\mathcal T:\mathcal S\to\mathbb R^L$ for some $L\in\mathbb N$, where
\[
\mathcal S=\mathcal S_0\cup F(\mathcal S_0),\qquad
\mathcal S_0=\{\{x\}:x\in\mathbb X_f\}.
\]
\end{assumption}
Thus, both singletons and their one-step reachable sets have unique representations. For fixed-complexity set classes, see \cite[Remark~6]{serry2026saferobust}; Section~\ref{sec:numerical-examples} gives the embedding used here.

\subsection{Local controller and Lyapunov function}
\label{sec:local-quadratic}
Let $\nu:\mathbb R^n\to\mathbb R_{\geq 0}$ be continuous and positive definite, and let $u_l$ be a local feedback law. We choose $c_1>0$ so that $\Omega(\nu,c_1)$ is compact and contained in $\mathbb X_f$, $u_l$ is admissible there, and $\nu(g_{u_l}(x))<\nu(x)$ for every nonzero state in this set. If $g_{u_l}$ is continuous and fixes the origin, this sublevel is forward invariant and provides a local ROA. Section~\ref{sec:numerical-examples} constructs this core using a clamped LQR controller. We use the running cost $\alpha(x)=\alpha_Z\Delta t\,\nu(x)$, with $\alpha_Z>0$ and time step $\Delta t$.

\subsection{Finite-horizon value function approximations}
\label{sec:labels-domain}
To approximate singleton values in Theorem~\ref{lem:value-properties}, we simulate $N_{\mathrm{traj}}$ trajectories from each label state. The random controls are drawn uniformly from $U$, independently across time and trajectories. The numerical runs also include one clamped-LQR rollout and one constant-input rollout per input-box vertex; $N_{\mathrm{traj}}$ counts all rollouts. The bounded label is
\begin{equation}
\begin{aligned}
\widehat{\mathcal V}_{N_s}(x)
&=\sum_{k=0}^{N_s}\min_{1\le j\le N_{\mathrm{traj}}}
      \alpha(\varphi_x^{\pi^j}(k)),\\
\widehat{\mathcal W}_{N_s}(x)
&=1-\exp(-\widehat{\mathcal V}_{N_s}(x)).
\end{aligned}
\end{equation}
We minimize separately at each horizon, so the minimizing samples need not come from one trajectory. Sampling overestimates the reachable-set minimum at each step, while truncation omits a nonnegative tail.

\section{Neural training procedure}
\label{sec:NN training}
We first approximate the set-based value function, whose singleton restriction $\omega_o$ then guides the learning of a neural controller. A final stage learns a value function for the resulting closed-loop dynamics. The first stage samples uniformly on $\mathbb X_f$; the later stages concentrate additional samples inside $\Omega(\omega_o,w_0)$, with $0<w_0<1$, where stabilization is predicted to be possible.

\subsection{Set-based value-function approximation}
\label{sec:training-original}

Let $\omega_{\theta_o}(z)=\sigma(y_{\theta_o}(z))$, where $y_{\theta_o}$ is a feedforward network with $L$ inputs, $\tanh$ hidden activations and one output, and $\sigma(t)=(1+\exp(-t))^{-1}$. For each collocation state $x$, write $a=\omega_{\theta_o}(\mathcal T(\{x\}))$ and $b=\omega_{\theta_o}(\mathcal T(F(\{x\})))$. The residual of \eqref{eq:ZubovEqn1} is $r_o(x)=a-b-\xi(\{x\})(1-b)$. The loss is
\begin{equation}\label{eq:training orig}
\begin{aligned}
\mathcal L_o(\theta_o)
&=\frac{\lambda_{\rm Bell}}{N_c}\sum_{i=1}^{N_c}r_o(x_i^c)^2\\
&\quad+\frac{\lambda_d}{N_d}\sum_{j=1}^{N_d}
  \bigl[\omega_{\theta_o}(\mathcal T(\{x_j^d\}))
  -\widehat{\mathcal W}_{N_s}(x_j^d)\bigr]^2\\
&\quad+\lambda_{bc}\,\omega_{\theta_o}(\mathcal T(\{0\}))^2 .
\end{aligned}
\end{equation}
We sample collocation and label states separately to combine the set-based equation with supervised estimates. The origin term encourages a small value where the sigmoid cannot attain zero. After training, write $\omega_o(x)=\omega_{\theta_o}(\mathcal T(\{x\}))$ for the state-space evaluation with the learned parameters.

\subsection{Greedy Controller Approximation}
\label{sec:training-controller}
For a symmetric input box with bounds $\pm\bar u_j$, let $\zeta_{\theta_p}$ denote the raw network output. We set
\[
\pi_{\theta_p,j}(x)=\bar u_j\tanh\!\bigl(\zeta_{\theta_p,j}(x)-\zeta_{\theta_p,j}(0)\bigr).
\]
This enforces the input bounds and gives $\pi_{\theta_p}(0)=0$. We form a grid $U_d\subset U$ with an odd number of evenly spaced values per axis, so $0\in U_d$. To enforce the one-step screening from Section~\ref{NN background}, we retain only $U_d(x_i)=\{u\in U_d:f(x_i,u)\in\mathbb X_f\}$ at each sampled state $x_i$. If this set is empty, the state is omitted from controller training. Otherwise we use
\begin{equation}
\begin{aligned} \label{eq:policy losses}
u^*(x_i)&\in\operatorname*{arg\,min}_{u\in U_d(x_i)}\sbvf(f(x_i,u)),\\
\omega_f^*(x_i)&:=\min_{u\in U_d(x_i)}\sbvf(f(x_i,u)),\\
J_{1,p}(\pi_{\theta_p},x_i)
&:= \big(\sbvf(g_{\pi_{\theta_p}}(x_i))-\omega_f^*({x}_i)\big)\\
J_{2,p}(\pi_{\theta_p},x_i)
&:=\left(\frac1m\sum_{j=1}^{m}
\left[\frac{\pi_{\theta_p,j}(x_i)-u_j^*(x_i)}
{u_{{\rm hi},j}-u_{{\rm lo},j}}\right]^2\right)^{1/2}.
\end{aligned}
\end{equation}

\begin{equation}
\label{controller loss}
\begin{aligned}
\mathcal L_p(\theta_p)
&=\frac1{N_\pi}\sum_{i=1}^{N_\pi}\Bigl(
\lambda_{1,p}J_{1,p}(\pi_{\theta_p},x_i)^2\\
&\hspace{2.4cm}+\lambda_{2,p}J_{2,p}(\pi_{\theta_p},x_i)^2\Bigr).
\end{aligned}
\end{equation}
The bounds $u_{{\rm lo},j}$ and $u_{{\rm hi},j}$ normalize the control error by the input range. We give greater weight to successor-value matching, since distinct controls can yield nearly identical values. Write $\pi_p:=\pi_{\widehat{\theta}_p}$ for the trained controller. The singleton value need not decrease under $\pi_p$, which motivates a separate closed-loop candidate.

\subsection{Closed-loop value-function refinement}
\label{sec:training-closed-loop}

To exploit the local stability of $u_l$ while learning the closed-loop value function, we introduce the continuous blend
\begin{equation}\label{blended_controller}
\pi_b(x)=(1-q(x))u_l(x)+q(x)\pi_p(x).
\end{equation}
The continuous weight $q:\mathbb R^n\to[0,1]$ vanishes at the origin and increases rapidly towards one beyond the local region, with $q(x)=1/2$ on $\nu(x)=c_1$. We choose $q$ so that the blended dynamics retain local exponential stability.

For continuous $g_{\pi_b}$ with a locally exponentially stable origin, the full-space characterization in \cite[Theorem~2]{serry2025safedomains} gives the DOA as $\{x:\mathcal W_c(x)<1\}$, where $\mathcal W_c(x)=1-\exp(-\sum_{k=0}^{\infty}\alpha(g_{\pi_b}^k(x)))$. Shifting this sum gives the successor relation used in the Zubov residual below; truncating it at $N_s$ gives the supervised label $\hat{\mathcal W}_c(x)$.

We initialize the embedded network $\omega'_{\theta_c}(z)=\sigma(y_{\theta_c}(z))$ from the original value network and use its singleton restriction $\omega_{\theta_c}(x)=\omega'_{\theta_c}(\mathcal T(\{x\}))$. We define the Zubov, data and gated decrease terms along $g_{\pi_b}$ as
\begin{equation}\label{cl governing}
\begin{aligned}
J_{Z,c}(x)&=\omega_{\theta_c}(x)-\omega_{\theta_c}(g_{\pi_b}(x))\\
&\quad-\xi(\{x\})(1-\omega_{\theta_c}(g_{\pi_b}(x))),\\
J_{D,c}(x)&=\omega_{\theta_c}(x)-\hat{\mathcal W}_c(x),\\
I_c(x)&=\omega_{\theta_c}(g_{\pi_b}(x))\\
&\quad-(1-\kappa)\omega_{\theta_c}(x),\\
H_0(x)&=\mathbf 1_{\{\omega_o(x)\le w_g\}}.
\end{aligned}
\end{equation}
The gate $H_0$ concentrates the decrease penalty on the candidate stabilization region, with $0<w_g<1$. For the constraint batch, let $N_G:=\sum_{i=1}^{N_c}H_0(x_i^c)$. The reported loss is
\begin{equation}\label{eq: cl loss}
\begin{aligned}
\mathcal L_c(\theta_c)
&=\frac{\lambda_{D,c}}{N_d}\sum_{j=1}^{N_d}J_{D,c}(x_j^d)^2\\
&\quad+\frac{\lambda_{{\rm Zubov},c}}{N_c}
\sum_{i=1}^{N_c}J_{Z,c}(x_i^c)^2\\
&\quad+\frac{\lambda_{{\rm dec},c}}{\max\{1,N_G\}}
\sum_{i=1}^{N_c}H_0(x_i^c)\operatorname{ReLU}(I_c(x_i^c))\\
&\quad+\lambda_{0,c}\,\omega_{\theta_c}(0)^2.
\end{aligned}
\end{equation}
Here $\operatorname{ReLU}(I_c)=\max\{I_c,0\}$, and the decrease term is zero when no constraint point passes the gate. The optional origin penalty, weighted by $\lambda_{0,c}\geq0$, encourages a small value at the target. Related Lyapunov penalties appear in \cite{dai2021lyapunovstable,dai2020counterexample,li2025twostage,yang2024lyapunov}. With the learned parameters fixed, write $\omega_c(x)=\omega_{\widehat{\theta}_c}(x)$.

\subsection{Threshold search}\label{sec:threshold-search}
On a grid in $\mathbb X_f$, we select candidate levels for the formal checks below. Let $c_2'$ be the smallest sampled $\nu(x)\ge c_1$ for which the local step leaves $\mathbb X_f$ or $\nu(g_{u_l}(x))-\nu(x)>-\epsilon$. After shrinking to $c_2$, take $w_1'$ as the smallest sampled $\omega_c(x)$ with $\nu(x)>c_2$. After shrinking to $w_1$, take $w_2'$ as the smallest sampled $\omega_c(x)\geq w_1$ for which $g_{\pi_p}(x)\notin\mathbb X_f$ or $\omega_c(g_{\pi_p}(x))-\omega_c(x)>-\epsilon$. In order, the shrinkages are
\[
\begin{aligned}
c_2&=c_1+\lambda_{c2}(c_2'-c_1),\\
w_1&=\lambda_{w1}w_1',\\
w_2&=w_1+\lambda_{w2}(w_2'-w_1),
\end{aligned}
\]
with each $\lambda$ in $(0,1)$. The resulting $w_2$ is a candidate upper level for $\omega_c$ until the formal checks in Section~\ref{sec:formal} certify it.

\section{Formal Verification}\label{sec:formal}
For verification, we replace the smooth blend in \eqref{blended_controller} with the switch $\Pi$ defined in Theorem~\ref{thm:asymptotic-convergence}, using $u_l$ on $\nu\le c_2$ and $\pi_p$ elsewhere. Although training uses the blend, we check the actual branches of the switch directly.

The verification checks extend quadratic decrease to $\nu\le c_2$, place the inner neural sublevel inside that region, and establish neural decrease and containment until local takeover. We ask $\alpha$-$\beta$-CROWN to rule out the negation of each implication for all $x\in\mathbb X_f$:
\begin{equation}
\begin{aligned}
c_1\leq \nu(x)\leq c_2
\implies& \\
g_{u_l}(x)\in \mathbb{X}_f
&\;\land\;
\nu(g_{u_l}(x))-\nu(x)<-\epsilon
\end{aligned}
\label{eq:case1}
\end{equation}
\begin{equation}
\omega_c(x)\leq w_1
\implies
\nu(x)<c_2 .
\label{eq:case2}
\end{equation}
\begin{equation}
\begin{aligned}
w_1\leq \omega_c(x)\leq w_2
\implies & \\
g_{\pi_p}(x)\in \mathbb{X}_f
&\;\land\;
\omega_c(g_{\pi_p}(x))-\omega_c(x)<-\epsilon
\label{eq:case3}
\end{aligned}
\end{equation}


\begin{lemma}[Finite entry]\label{lem:finite-entry}
Let $V:\mathbb{R}^n\to\mathbb{R}$ and suppose that, along a trajectory $x_k$, there exist $a_1<a_2$ and $\epsilon>0$ such that
\[
a_1\leq V(x_k)\leq a_2
\quad\Longrightarrow\quad
V(x_{k+1})-V(x_k)<-\epsilon .
\]
If $V(x_0)\leq a_2$, then either $V(x_0)<a_1$ or there exists a finite $t\in\mathbb{Z}_+$ such that $V(x_t)<a_1$.
\end{lemma}

\begin{theorem}\label{thm:asymptotic-convergence}
Let $0<c_1<c_2$, $w_1<w_2$, and $\epsilon>0$.
Let $u_l$ and $\pi_p$ take values in the admissible input set $U$.
Suppose $\nu$ is continuous and positive definite, the compact
set $\Omega(\nu,c_1)$ is contained in $\mathbb X_f$ and is a
positively invariant region of attraction for $u_l$, and the
origin is asymptotically stable under $u_l$. Assume that
\eqref{eq:case1}, \eqref{eq:case2}, and \eqref{eq:case3}
hold for every $x\in\mathbb X_f$. Define
\[
E:=\mathbb X_f\cap\Omega(\nu,c_2),\qquad
S:=\mathbb X_f\cap\Omega(\omega_c,w_2).
\]
Then $E\cup S$ is forward invariant under
\[
\Pi(x)=\begin{cases}
u_l(x),&\nu(x)\leq c_2,\\
\pi_p(x),&\nu(x)>c_2.
\end{cases}
\]
Every trajectory starting in $E\cup S$ remains in $\mathbb X_f$
and converges to the origin. The origin is asymptotically stable
under $\Pi$. In particular, $S$ is a certified set of initial
conditions, and $E\cup S$ is a forward-invariant inner
approximation of the DOS.
\end{theorem}

\begin{proof}
First consider $x_0\in E$. The controller uses $u_l$.
If $\nu(x_k)\leq c_1$, the trajectory stays in the invariant
local core and converges. Otherwise, $c_1<\nu(x_k)\leq c_2$,
and \eqref{eq:case1} gives
\[
x_{k+1}\in\mathbb X_f,\qquad
\nu(x_{k+1})<\nu(x_k)-\epsilon\leq c_2.
\]
Thus $E$ is forward invariant; Lemma~\ref{lem:finite-entry} guarantees entry into the local core in finite time, after which the trajectory converges.

Now consider $x_0\in S\setminus E$. Until first entry into
$E$, the controller uses $\pi_p$ and $\nu(x_k)>c_2$.
The contrapositive of \eqref{eq:case2} gives
$\omega_c(x_k)>w_1$. Whenever $x_k\in S\setminus E$,
\eqref{eq:case3} therefore implies
\[
x_{k+1}\in\mathbb X_f,\qquad
\omega_c(x_{k+1})<\omega_c(x_k)-\epsilon<w_2.
\]
The next state lies in $S$ or $E$. If entry into $E$ never occurred, the repeated decreases would force $\omega_c(x_k)<w_1$ in finite time (Lemma~\ref{lem:finite-entry}), contradicting \eqref{eq:case2}. Thus the trajectory enters $E$, after which the first case applies.
These cases also prove forward invariance of $E\cup S$.

Finally, $\Omega(\nu,c_1)$ contains a neighborhood of the
origin, and $\Pi=u_l$ throughout this invariant core.
Local asymptotic stability under $u_l$ therefore transfers to $\Pi$.
\end{proof}


\section{Numerical Examples}\label{sec:numerical-examples}
We ran $\alpha$-$\beta$-CROWN on an NVIDIA GeForce RTX~4070 Laptop GPU. All four systems passed the three checks in Section~\ref{sec:formal} (Table~\ref{tab:certified-results}). Each verification box $\mathbb X_f$ also served to screen control labels during training. By Theorem~\ref{thm:asymptotic-convergence}, trajectories starting in $E\cup S$ remain in $\mathbb X_f$ and converge to the origin under $\Pi$. 

\begin{table*}[t]
\centering\footnotesize
\caption{Certificate settings and formal outcomes for the switching controller $\Pi$. The verification box is $\mathbb X_f=\prod_j[-\bar x_{f,j},\bar x_{f,j}]$. Solver time sums the three successful checks only.}
\label{tab:certified-results}
\begin{tabular*}{\textwidth}{@{\extracolsep{\fill}}lrrrr@{}}
\toprule
 & Radial oscillator & Van der Pol & Path tracking & Torque-rate pendulum\\
\midrule
Input bound $\bar u$ & $2$ & $1$ & $0.84$ & $5$\\
Step size $\Delta t$ & $0.05$ & $0.01$ & $0.05$ & $0.05$\\
Box radii $\bar x_f$ & $(2,2)$ & $(5.9605,22.7374)$ & $(36.3798,23.2831)$ & $(4.6813,9.3132,5)$\\
Local level $c_1$ & $0.263158$ & $0.11767$ & $0.197415$ & $1.08686\times10^{-5}$\\
Switch level $c_2$ & $0.927441$ & $182.813$ & $77.2114$ & $0.263907$\\
Inner neural level $w_1$ & $0.303721$ & $0.0519467$ & $0.0531984$ & $0.143727$\\
Certified neural level $w_2$ & $0.980942$ & $0.894096$ & $0.917975$ & $0.407895$\\
Verification margin $\epsilon$ & $1\times10^{-8}$ & $1\times10^{-8}$ & $1\times10^{-6}$ & $1\times10^{-8}$\\
Formal checks proved & 3/3 & 3/3 & 3/3 & 3/3\\
Solver time for proved checks (s) & $115.492$ & $133.712$ & $125.420$ & $212.453$\\
\bottomrule
\end{tabular*}
\end{table*}

\paragraph{Common setup}
The target is the origin and each system is affine in the input with a symmetric input box. For $f(x,u)=f_0(x)+B(x)u$, we embed $F(\{x\})$ by its centre and generators $(f_0(x),\bar u_1 B_1(x),\ldots,\bar u_m B_m(x))$, and $\{x\}$ by $(x,0,\ldots,0)$. The discrete Riccati equation for the linearization gives $P$ and $K$. We use $\nu(x)=x^\top Px$, $u_l(x)=\operatorname{clamp}(-Kx,U)$, and $\alpha(x)=\alpha_Z\Delta t\,\nu(x)$. The analytic level $c_1$ ensures local decrease, box containment and input admissibility. We use $q(x)=\tanh((\log 3)\nu(x)/(2c_1))$ in \eqref{blended_controller}. Here $q(x)=O(\|x\|^2)$; since both feedback laws are locally Lipschitz and vanish at the origin, $\pi_b(x)-u_l(x)=O(\|x\|^3)$, preserving the Schur linearization. The supplementary material on GitHub details the local certificate and box expansion, network architectures, training and sampling settings, threshold searches, solver outcomes, and additional plots and rollout comparisons.

\begin{figure*}[t]
    \centering
    \begin{minipage}[t]{0.49\textwidth}
        \centering
        \includegraphics[width=\linewidth]{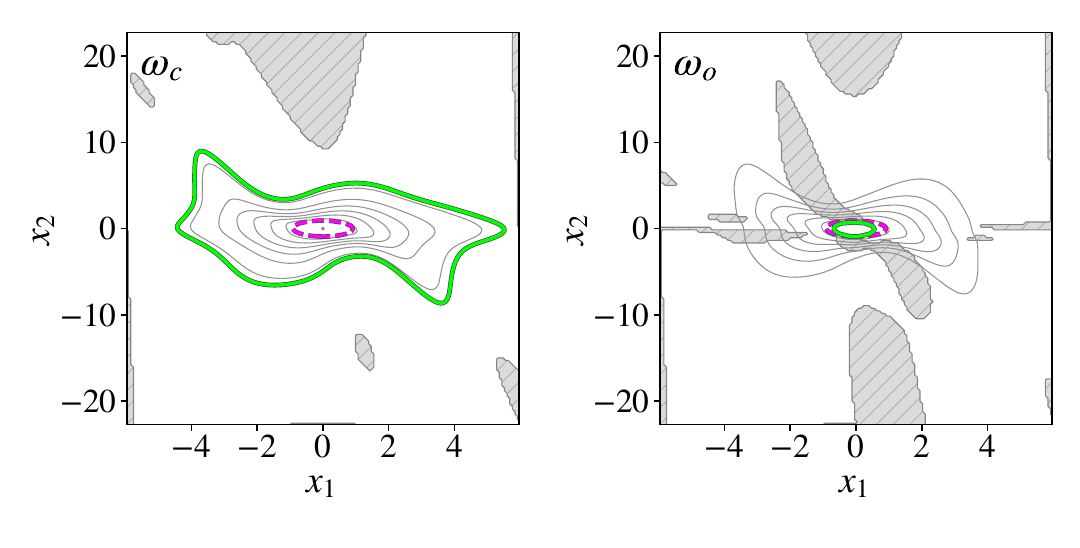}\\[-1mm]
        {\footnotesize (a) Van der Pol oscillator}
    \end{minipage}\hfill
    \begin{minipage}[t]{0.49\textwidth}
        \centering
        \includegraphics[width=\linewidth]{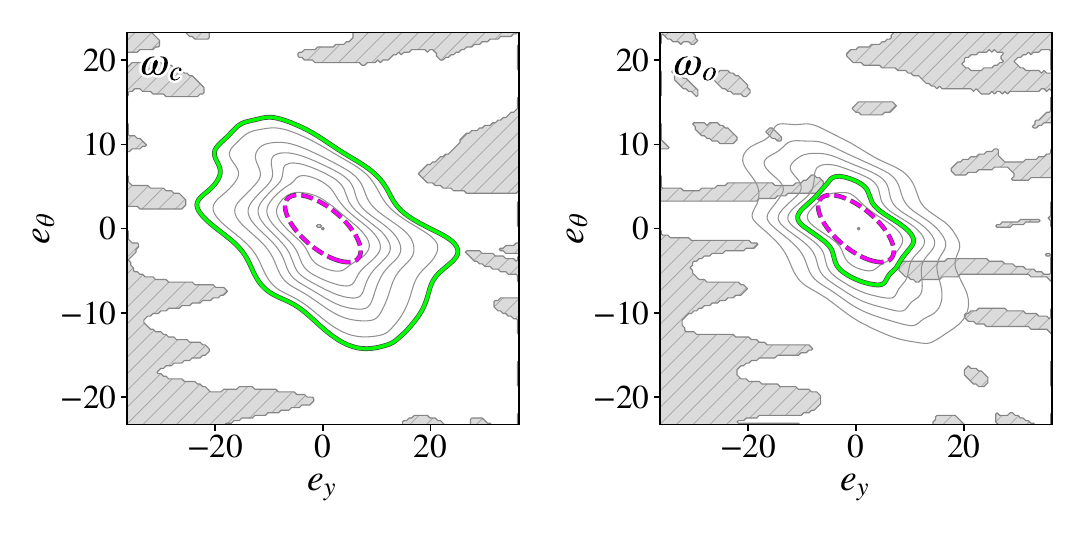}\\[-1mm]
        {\footnotesize (b) Path tracking}
    \end{minipage}
    \caption{The dashed magenta curve marks the switch at $\nu=c_2$. The solid green curve marks the certified level $\omega_c=w_2$ for the switching controller $\Pi$ (left) and the sampled upper level of $\omega_o$ (right). In the right panels, we minimize $\omega_o(f(x,u))$ over the full input grid before checking successor containment. Gray curves show other levels. Hatching marks a failed decrease or containment test.}
    \label{fig:certified-examples}
\end{figure*}

\paragraph{Sheared oscillator}
To assess the size of the certified ROA against a known DOS, we consider an unstable oscillator with a nonlinear shear. Let $a=5/4$, $b=9/16$, and $\phi(p)=2\sin^4(2\pi p/5)$. The discrete-time dynamics with $|u|\leq1$ are
\[
f(x,u)=\begin{pmatrix}
a(x_2-\phi(x_1))\\
-ax_1+bu+\phi(a(x_2-\phi(x_1)))
\end{pmatrix}.
\]
Using the coordinates $p=x_1$, $s=x_2-\phi(p)$, we derive the exact DOS (see \ref{app:shear-dos}):
\[
\mathcal D_{\{0\}}=
\{x\in\mathbb R^2: |x_1|<5/4,\ |x_2-\phi(x_1)|<1\}.
\]
The shear preserves area, so the DOS has area $5$. Midpoint quadrature
on a $3600\times3600$ grid in $[-3,3]^2$ estimates the area of the
verified region $E\cup S$ as $3.063$, or $61.25\%$ of the DOS.
The quadratic region $E$ alone covers $3.41\%$. The exact DOS is used only for evaluation, not for training or verification.

\paragraph{Torque-rate pendulum}
With $x=(\theta,\omega,\tau)$ and torque-rate input $u$, the implemented update is
\[
f(x,u)=\begin{pmatrix}
\theta+0.05\omega\\
\omega+0.15\bigl(-4.905\sin\theta+\tau\bigr)\\
\tau+0.05u
\end{pmatrix}.
\]
We check the torque constraint $|\tau+0.05u|\leq 5$ directly, without clipping.

To assess the utility of $\omega_o$ for control synthesis, we compare greedy minimization of $\omega_o(f(x,u))$, $\nu(f(x,u))$, and $\|f(x,u)\|^2$. Each policy searches 51 uniformly spaced controls with $f(x,u)\in\mathbb X_f$. We draw 500 states per group, exclude the 45 already in $E$, and count first entries into $E$ within 5,000 steps.
\begin{center}
\footnotesize
\begin{tabular*}{\linewidth}{@{\extracolsep{\fill}}lrrr@{}}
\toprule
Initial state & $\omega_o$ & $\nu$ & $\|\cdot\|^2$\\
\midrule
$\omega_o(x_0)<0.9$ & $455/455$ & $416/455$ & $38/455$\\
$\omega_o(x_0)\geq 0.9$ & $101/500$ & $79/500$ & $0/500$\\
\bottomrule
\end{tabular*}
\end{center}
The other trajectories terminated when no grid control kept the successor in $\mathbb X_f$. These empirical results favor the set-based objective over the simpler alternatives.

\paragraph{Path tracking}
We consider the path-tracking benchmark of \cite{shi2024certifiedtraining,li2025twostage}, with lateral and heading errors $x=(e_y,e_\theta)$. For $\Delta t=0.05$ and $|u|\leq0.84$,
\[
f(x,u)=\begin{pmatrix}
e_y+2\Delta t\sin e_\theta\\
e_\theta+\Delta t\left(2u+0.2-\dfrac{\cos e_\theta}{5-\sin e_\theta}\right)
\end{pmatrix}.
\]
We set $\alpha_Z=0.001$. Figure~\ref{fig:certified-examples}(b) illustrates the enlargement obtained through closed-loop refinement relative to the sampled $\omega_o$ contour.

\paragraph{Forced Van der Pol oscillator}
We consider the forced oscillator benchmark \cite{shi2024certifiedtraining,li2025twostage}, discretized with $\Delta t=0.01$ and $|u|\leq1$:
\[
f(x,u)=\begin{pmatrix}
x_1+\Delta t\,x_2\\
x_2+\Delta t((1-x_1^2)x_2-x_1+u)
\end{pmatrix}.
\]
As in path tracking (Figure~\ref{fig:certified-examples}(b)), the certified region extends beyond the sampled original-value contour (Figure~\ref{fig:certified-examples}(a)). Here we can also demonstrate why lack of one-step decrease of the learned original value does not preclude stabilization.

Consider the rectangle $R=[-0.2,-0.1]\times[-1.9,-1.7]$. Throughout $R$, interval bounds give
\[
\nu(x)>618>c_2,\qquad \omega_c(x)<0.437<w_2.
\]
Thus $R\subset S\setminus E$, and Theorem~\ref{thm:asymptotic-convergence} guarantees convergence under $\Pi$. Nevertheless, for every $x\in R$,
\[
\min_{u\in[-1,1]}\bigl[\omega_o(f(x,u))-\omega_o(x)\bigr]>10^{-3}.
\]
We verified this inequality on $25$ subrectangles using first-order Taylor expansions with interval bounds on the remainders. This establishes failure of strict decrease for the learned $\omega_o$, not for the exact singleton value.

For $x_0=(-0.15,-1.8)$, $\omega_o$ rose from $0.3931$ to $0.4370$ over the first $19$ steps under $\Pi$, while $\omega_c$ fell from $0.3681$ to $0.3442$. The trajectory entered $E$ at step $247$. From the same initial state, minimizing $\omega_o(f(x,u))$ over a uniform $51$-point grid on $[-1,1]$ at each step led to entry at step $248$.

\section{Conclusion}\label{sec:concllusion}
The controller-independent DOS characterization motivates both the greedy-feedback stability results and our neural controller synthesis. Learning a separate closed-loop candidate enables us to verify the switching feedback without requiring the original value approximation to be a CLF. In all four examples, the resulting certified inner approximations of the DOS extend substantially beyond the corresponding certified quadratic regions. Future work will investigate counterexample-guided refinement to improve coverage and reduce the cost of control-grid labeling in higher dimensions.

\clearpage
\appendix
\section{Proof of Theorem~\ref{thm:greedy}}\label{app:greedy}
\begin{proof}
Set $w_\star(x)=\min_{u\in U}w(f(x,u))$. Compactness of $U$ gives attainment, and local uniform continuity of $w\circ f$ gives
\[
|w_\star(x)-w_\star(z)|
\le \max_{u\in U}|w(f(x,u))-w(f(z,u))|
\xrightarrow[z\to x]{}0.
\]
For $x\in\mathcal D_{\mathcal A}$, the first input of a stabilizing sequence has a successor in $\mathcal D_{\mathcal A}$. Thus
\begin{align*}
w_\star(x)&<1,\\
v_\star(x)&=-\log(1-w_\star(x))<\infty,\\
\operatorname*{arg\,min}_{u\in U}v(f(x,u))
&=\operatorname*{arg\,min}_{u\in U}w(f(x,u)),\\
v(f(x,\tilde u_\star(x)))&=v_\star(x)<\infty
\ \Longrightarrow\ g_\star(x)\in\mathcal D_{\mathcal A}.
\end{align*}

For the defect, set $m_k(x)=\Psi(\mathcal R(\{x\},k))$. For $x\in\mathcal D_{\mathcal A}$ and $u\in U$,
\begin{align*}
\mathcal R(\{f(x,u)\},k)&\subseteq\mathcal R(\{x\},k+1),\\
m_k(f(x,u))&\ge m_{k+1}(x),\\
v(f(x,u))&=\sum_{k\ge0}m_k(f(x,u))\\
&\ge\sum_{k\ge0}m_{k+1}(x)=v(x)-\alpha(x),\\
\delta(x)&=\alpha(x)+v_\star(x)-v(x)\ge0.
\end{align*}
The sums are nonnegative, including when $v(f(x,u))=\infty$. Continuity of $v_\star$ and $\delta$ on the DOS follows from their displayed formulas.

For $x\in\mathcal A$, controlled invariance gives
\begin{align*}
\exists u\in U:\ v(f(x,u))=0
&\ \Longrightarrow\ v_\star(x)=\delta(x)=0\\
&\ \Longrightarrow\ g_\star(x)\in v^{-1}(0)=\mathcal A .
\end{align*}
This holds for every minimizing selector.
\end{proof}

\section{Proof of Theorem~\ref{thm:main}}\label{app:dos-lyapunov}
\begin{proof}
Write $d(x)=\dist(x,\mathcal A)$ and $x_{k+1}=g_\star(x_k)$. By Theorem~\ref{thm:greedy}, the iterates remain in $\mathcal D_{\mathcal A}$. There, $v$ and $\delta$ are continuous, hence so is $L_\theta$, and
\[
L_\theta|_{\mathcal A}=0,\qquad
L_\theta(x)\ge v(x)\ge\alpha(x)
\ge\underline\alpha\,d(x)^{\bar p}.
\]

For finite $c\ge0$, let $\Omega_c=\{x\in\mathcal D_{\mathcal A}:L_\theta(x)\le c\}$. Then
\begin{align*}
K_c&=\{v\le c\}=\{w\le1-e^{-c}\}\subseteq\mathcal D_{\mathcal A},\\
x\in K_c&\ \Longrightarrow\
d(x)\le(c/\underline\alpha)^{1/\bar p},\\
\Omega_c&=\{x\in K_c:L_\theta(x)\le c\}.
\end{align*}
Continuity of $w$ and compactness of $\mathcal A$ make $K_c$ compact; $\Omega_c$ is closed in $K_c$.

For the local upper bound, let $C_\theta=\max\{1,\theta\}$. The standing comparison estimate gives, for $0\le s\le r$,
\begin{align*}
B(s)&=\overline\alpha M^{\bar p}
        \sum_{k\ge0}\lambda(s,k)^{\bar p},\\
\lambda(s,k)^{\bar p}
&\le r^{\bar p-p}\lambda(r,k)^p,\qquad
\sum_{k\ge0}\lambda(r,k)^p<\infty .
\end{align*}
The series is uniformly convergent; $B$ is continuous, nondecreasing and $B(0)=0$. For $d(x)\le r$, take a locally stabilizing trajectory $y_k=\varphi_x^\pi(k)$. Using this trajectory and its tail,
\begin{align*}
v(x)&\le\sum_{k\ge0}\alpha(y_k)\le B(d(x)),\\
\alpha(x)+v_\star(x)
&\le\alpha(x)+v(y_1)\\
&\le\sum_{k\ge0}\alpha(y_k)\le B(d(x)),\\
L_\theta(x)&=(1-\theta)v(x)+\theta(\alpha(x)+v_\star(x))\\
&\le C_\theta B(d(x)).
\end{align*}
The last line uses a convex combination for $\theta\le1$ and drops the nonpositive first term for $\theta>1$.

By greediness and the hypothesis on $\delta$,
\begin{align*}
v(g_\star(x))-v(x)&=-\alpha(x)+\delta(x),\\
L_\theta(g_\star(x))-L_\theta(x)
&=-\alpha(x)+(1-\theta)\delta(x)\\
&\quad+\theta\delta(g_\star(x))\\
&\le -(1-q)\alpha(x).
\end{align*}
On $\mathcal A$ both sides vanish by invariance. Hence $\Omega_c$ is forward invariant.

For stability, fix $\varepsilon>0$ and choose $0<\eta\le r$ so that
$C_\theta B(\eta)<\underline\alpha\,\varepsilon^{\bar p}$. If $d(x_0)<\eta$, then
\begin{align*}
\underline\alpha\,d(x_k)^{\bar p}
&\le L_\theta(x_k)\le L_\theta(x_0)\\
&\le C_\theta B(\eta)<\underline\alpha\,\varepsilon^{\bar p}.
\end{align*}
For any $x_0\in\mathcal D_{\mathcal A}$, telescoping yields
\begin{align*}
(1-q)\sum_{k=0}^{N-1}\alpha(x_k)
&\le L_\theta(x_0)-L_\theta(x_N)\le L_\theta(x_0),\\
\sum_{k\ge0}d(x_k)^{\bar p}
&\le\frac{L_\theta(x_0)}{(1-q)\underline\alpha}<\infty,\\
d(x_k)&\longrightarrow0 .
\end{align*}
Conversely, convergence under any admissible extension gives a stabilizing input sequence, so its initial state belongs to $\mathcal D_{\mathcal A}$. Thus the basin equals $\mathcal D_{\mathcal A}$.
\end{proof}
\section{Exact DOS of the sheared oscillator}
\label{app:shear-dos}
\begin{theorem}\label{thm:shear-dos}
For the sheared oscillator of Section~\ref{sec:numerical-examples},
the DOS in $(p,s)$ coordinates is the open rectangle
$(-a,a)\times(-1,1)$. The same set is obtained when all states
must remain in $\mathbb X_f=[-3,3]^2$.
\end{theorem}
\begin{proof}
Since $p_{k+1}=as_k$, eliminating $s_k$ gives
\[
 p_{k+2}=-a^2p_k+ab u_k .
\]
Every admissible input therefore satisfies
\[
 |p_{k+2}|-a\ \geq\ a^2(|p_k|-a).
\]
If $|p_0|\geq a$, the even subsequence stays outside $(-a,a)$.
If $|s_0|\geq1$, then $|p_1|\geq a$ and the same holds for the odd
subsequence. This proves necessity, including both boundaries.

For sufficiency, take $|p_0|<a$ and $|p_1|=a|s_0|<a$.
The feedback $u_k=\operatorname{clamp}(ap_k/b,[-1,1])$ yields
\[
 |p_{k+2}|=\max\{a^2|p_k|-ab,0\}.
\]
For $0<|p_k|<a$ the right side is strictly smaller than $|p_k|$.
While it remains positive, the distance $a-|p_k|$ to the boundary
is multiplied by $a^2>1$ every two steps. Hence each subsequence
reaches zero in finite time and stays there. Since $s_k=p_{k+1}/a$,
the state reaches the origin. Moreover,
$\max\{|p_k|,a|s_k|\}=\max\{|p_k|,|p_{k+1}|\}$ is nonincreasing,
which gives Lyapunov stability. The feedback preserves the rectangle,
whose inverse image satisfies $|x_1|<5/4$ and $-1<x_2<3$.
Finally, the inverse shear $(p,s)\mapsto(p,s+\phi(p))$ has unit
Jacobian determinant, so the area is $4a=5$.
\end{proof}

\bibliographystyle{elsarticle-num}
\bibliography{References}

\end{document}